\documentclass[11pt]{article}
\usepackage[a4paper,top=1.05in,bottom=1.05in,left=1in,right=1in]{geometry}
\usepackage{amsmath,amssymb,amsthm,mathtools}
\allowdisplaybreaks[4]
\usepackage[T1]{fontenc}\usepackage{newtxtext,newtxmath,microtype}
\usepackage{titlesec}
\titleformat{\section}{\normalfont\Large\bfseries}{\thesection}{0.75em}{}
\titleformat{\subsection}{\normalfont\large\bfseries}{\thesubsection}{0.75em}{}
\titlespacing*{\section}{0pt}{2.6ex plus 0.8ex minus 0.2ex}{1.2ex plus 0.2ex}
\titlespacing*{\subsection}{0pt}{2.0ex plus 0.6ex minus 0.2ex}{0.9ex plus 0.2ex}
\usepackage{fancyhdr}
\fancypagestyle{plain}{\fancyhf{}\fancyfoot[C]{\thepage}}
\usepackage[dvipsnames]{xcolor}
\definecolor{linkblue}{RGB}{20,67,128}
\definecolor{citegreen}{RGB}{25,105,80}
\definecolor{urlpurple}{RGB}{100,55,125}
\usepackage[colorlinks=true,linkcolor=linkblue,citecolor=citegreen,urlcolor=urlpurple,plainpages=false,hypertexnames=false]{hyperref}
\usepackage{bookmark}

\numberwithin{equation}{section}
\newtheorem{thm}{Theorem}[section]
\newtheorem{lem}[thm]{Lemma}
\newtheorem{prop}[thm]{Proposition}
\theoremstyle{remark}
\newtheorem{rem}[thm]{Remark}
\newcommand{\R}{\mathbb R}
\newcommand{\HH}{\mathbf H}
\newcommand{\dd}{\,\mathrm d}
\DeclareMathOperator{\dist}{dist}
\DeclareMathOperator{\tr}{tr}
\newcommand{\one}{\mathbf 1}

\title{Rigidity of translating solitons with finite total curvature}
\author{Yongheng Han}
\date{\today}

\begin{document}
	\maketitle
	\begingroup
	\renewcommand{\thefootnote}{}
	\begin{NoHyper}
	\end{NoHyper}
	\endgroup
	
	\begin{abstract}
		We show that every connected, properly immersed translating soliton of dimension \(n\ge 2\) with finite total curvature is an affine \(n\)-plane parallel to its translation vector. This rigidity holds in arbitrary codimension.

	\end{abstract}
	
	\section{Introduction}

	A translating soliton of mean curvature flow is a smooth immersion
	$X:\Sigma^n\to\R^{n+k}$ satisfying
	\begin{equation}\label{eq:translator}
		\HH=V^\perp
	\end{equation}
	for a fixed nonzero vector $V\in\R^{n+k}$. We give $\Sigma$ the
	induced metric $g$ and write $A$ for the normal-bundle-valued
	second fundamental form and $\HH=\Delta_\Sigma X$ for its trace.
	At $p\in\Sigma$, let $T(p)=dX_p(T_p\Sigma)$ and $N(p)=T(p)^\perp$.
	Superscripts $\top$ and $\perp$ denote projections to these spaces.
	The translates $X_t(p)=X(p)+tV$ solve mean curvature flow up to
	tangential reparametrization and have the same induced metric $g$.
	
	We consider the total curvature
	\begin{equation}\label{eq:energy}
		\Lambda=\int_\Sigma |A|^n\dd\mu.
	\end{equation}
	The integral is invariant under dilations. In dimension two, Khan
	\cite{Khan} proved rigidity for one-ended embedded translators with
	finite total curvature and obtained graphical asymptotics for their
	ends in general. Lynch--Tinaglia \cite{LT} proved rigidity for complete
	properly immersed translating surfaces with finitely many ends
	asymptotic to vertical planes. Their Corollary~1.2 gives the
	finite-total-curvature result for embedded surfaces. Han--Li--Sun--Zhou
	\cite{HLSZ} proved the corresponding result for complete immersed
	two-dimensional translators in $\R^4$, with the case of $\R^3$ as
	a corollary.
	
	\begin{thm}\label{thm:main}
		Let $n\ge2$ and $k\ge1$. Let $X:\Sigma^n\to\R^{n+k}$ be a smooth,
		proper translating immersion of a connected manifold without boundary,
		with nonzero translation vector $V$. If \eqref{eq:energy} is finite,
		then $X$ is an isometry onto an affine $n$-plane parallel to $V$.
		The same conclusion holds if properness is replaced by completeness
		of the induced metric.
	\end{thm}

	\noindent\textbf{Structure of this paper.} Section~\ref{sec:curvature} proves the anisotropic curvature estimate.
	Section~\ref{sec:ends} proves properness, constructs the horizontal
	graphs, and pairs their tails. For $n=2$, the two ray limits of a
	slice are shown to agree by transporting them to levels of increasing
	absolute height. Section~\ref{sec:flux} proves graphical gradient decay and the
	vanishing of the vertical flux of each end.
	
	$\\$
	\textbf{Disclosure of AI use.}
	This paper was developed with AI assistance.
	The principal AI tools were ChatGPT-6 Astra. The authors take full responsibility for the content of this
	article, including its mathematical claims, arguments, and conclusions. $\\$
	
	\noindent
	\textbf{Acknowledgments.}
	The author would like to thank Bing Wang for suggesting this problem several years ago. The author would also like to thank Ilyas Khan for communication. The author is supported by the Project of Stable Support for Youth Team in
	Basic Research Field, Chinese Academy of Sciences (YSBR-001). 
	\section{Local curvature estimates}\label{sec:curvature}
	
	Properness implies completeness of the induced metric: an intrinsic
	Cauchy sequence has bounded ambient image and therefore lies in a
	compact inverse image of an ambient closed ball. We work throughout
	this section with a complete immersion. Properness will only be
	established in Section~\ref{sec:ends}. Throughout the section we assume
	that the critical total curvature $\Lambda$ in \eqref{eq:energy} is finite.
	
	Under the dilation $X\mapsto cX$, the translation vector becomes
	$V/c$, while \eqref{eq:energy} is unchanged. We may therefore assume
	$|V|=1$. Put
	\begin{equation}\label{eq:coordinates}
		z=\langle X,V\rangle,\qquad x'=X-zV,\qquad
		\rho=|x'|,\qquad r=|X|,\qquad a=|A|.
	\end{equation}
	We write $B_R(b)$ for an ambient ball and $B_R^\Sigma(p)$ for an
	intrinsic ball. All curvature integrals are taken over the parameter
	manifold, retaining every sheet of the immersion. We write $\omega_m$
	for the volume of the Euclidean unit $m$-ball. The translator
	equation implies
	\begin{equation}\label{eq:height}
		dX(\nabla z)=V^\top,\qquad
		|\nabla z|^2=1-|\HH|^2,\qquad
		\Delta_\Sigma z=|\HH|^2.
	\end{equation}
	For $X_t=X+tV$, define
	\begin{equation}\label{eq:localenergy}
		\mathcal E_t(b,R)
		=\int_{X_t^{-1}(B_R(b))}a^n\dd\mu,
		\qquad
		\mathcal P_R(b)
		=\{(q,t):-R^2\le t\le0,\ |X_t(q)-b|<R\}.
	\end{equation}
	
	Let $\psi_t$ be the complete flow of $-\nabla z$. Then
	\begin{equation}\label{eq:normalparam}
		F_t=X_t\circ\psi_t,\qquad \partial_tF_t=\HH_t,
		\qquad g_t=\psi_t^*g.
	\end{equation}
	Indeed, $|\nabla z|\le1$ and
	$\partial_tF_t=V-V^\top=V^\perp$. Changing variables by $\psi_t$
	gives
	\begin{equation}\label{eq:materialenergy}
		\mathcal E_t(b,R)
		=\int_{F_t^{-1}(B_R(b))}|A_t|^n\dd\mu_t.
	\end{equation}
	For a translator with an arbitrary constant vector $W$, the same
	construction uses the bounded vector field
	$-\nabla\langle X,W\rangle$. Thus normal parametrizations exist
	after every parabolic rescaling, even when the rescaled speed is large.
	
	In normal parameters, the curvature evolution in arbitrary codimension
	\cite[equation~(27)]{AB} is
	\begin{equation}\label{eq:evol0}
		(\partial_t-\Delta)|A_t|^2
		=-2|\nabla A_t|^2+\mathcal R_t,
		\qquad 0\le\mathcal R_t\le C_A|A_t|^4,
		\qquad C_A=10.
	\end{equation}
	More explicitly, for the shape matrices $A^\alpha$ in a normal
	orthonormal frame,
	\[
	\mathcal R_t
	=2\sum_{\alpha,\beta}
	\left(\langle A^\alpha,A^\beta\rangle^2
	+|A^\alpha A^\beta-A^\beta A^\alpha|^2\right).
	\]
	The bounds $|ST|\le|S||T|$ and
	$|ST-TS|\le2|S||T|$ give the stated value of $C_A$.
	Time subscripts are omitted at $t=0$.
	For $n\ge2$, the chain rule consequently gives, in the weak sense
	across the zero set of $A_t$,
	\begin{equation}\label{eq:power-evolution}
		(\partial_t-\Delta)|A_t|^n
		\le \frac{nC_A}{2}|A_t|^{n+2}.
	\end{equation}
	
	\subsection{A local mean-value estimate and intrinsic decay}
	
	Suppose that $|A|\le K$ on $B_s^\Sigma(p)$, and set
	$\delta=\frac18\min\{s,(1+K)^{-1}\}$.
	Let $P_q$ denote the orthogonal projection onto $T(q)$.
	Along a smooth curve $\sigma$, relative to
	$T(\sigma(t))\oplus N(\sigma(t))$,
	\[
	\frac{d}{dt}P_{\sigma(t)}
	=\begin{pmatrix}0&B_t^*\\ B_t&0\end{pmatrix},
	\qquad B_t(dX(w))=A(\dot\sigma(t),w),
	\qquad
	\left\|\frac{d}{dt}P_{\sigma(t)}\right\|_{\mathrm{op}}
	\le |A(\sigma(t))|\,|\dot\sigma(t)|.
	\]
	Integration along a minimizing geodesic yields
	\[
	\|P_q-P_p\|_{\mathrm{op}}
	\le K\operatorname{dist}_\Sigma(p,q)
	\le4K\delta\le\frac12,
	\qquad q\in B_{4\delta}^\Sigma(p).
	\]
	Put $\pi(q)=P_p(X(q)-X(p))$. For $w\in T_q\Sigma$,
	\[
	|(I-P_p)dX_q(w)|\le\frac12|w|,
	\qquad
	|D\pi_q(w)|^2
	=|w|^2-|(I-P_p)dX_q(w)|^2
	\ge\frac34|w|^2.
	\]
	Thus $D\pi_q$ is invertible and
	$\|(D\pi_q)^{-1}\|_{\mathrm{op}}\le2/\sqrt3$.
	
	For $v\in B_{3\delta/2}^{T(p)}(0)$, consider
	\[
	\dot\gamma_v(t)=(D\pi_{\gamma_v(t)})^{-1}v,
	\qquad \gamma_v(0)=p.
	\]
	On its interval of existence in $0\le t\le1$,
	\[
	\pi(\gamma_v(t))=tv,
	\qquad
	\operatorname{dist}_\Sigma(p,\gamma_v(t))
	\le\int_0^t|\dot\gamma_v(\tau)|\,d\tau
	\le\frac{2t}{\sqrt3}|v|<\sqrt3\delta.
	\]
	By completeness,
	$\overline{B_{2\delta}^\Sigma(p)}\Subset B_{4\delta}^\Sigma(p)$
	is compact, so $\gamma_v$ extends to $[0,1]$.
	The map $\Psi(v)=\gamma_v(1)$ is smooth and satisfies
	$\pi\circ\Psi=\mathrm{id}$. Hence
	\[
	X(\Psi(v))=X(p)+v+u(v),
	\qquad u(v)\in N(p),\qquad u(0)=0,
	\]
	and
	\[
	D\Psi_v=(D\pi_{\Psi(v)})^{-1},
	\qquad
	\|Du(v)\|_{\mathrm{op}}
	\le\frac12\|D\Psi_v\|_{\mathrm{op}}
	\le\frac1{\sqrt3}<1.
	\]
	The restriction of $\Psi$ to $\overline{B_\delta^{T(p)}(0)}$
	is therefore a smooth embedding whose image is a compact
	parameter disk through $p$, on which $X$ is graphical with
	slope at most one. No intrinsic injectivity-radius bound
	is required.
	
	\begin{lem}\label{lem:meanvalue}
		Let $X$ be a complete translator with any constant translation vector $W$;
		in this lemma define $\mathcal E_t$ and $\mathcal P_R$ using $X_t=X+tW$.
		Let $p\in\Sigma$ and $b=X(p)$. If
		\[
		a(q)\le K\qquad\text{for }(q,t)\in\mathcal P_1(b),
		\]
		then
		\begin{equation}\label{eq:meanvalue}
			a(p)^n\le C(n,k,K)
			\int_{-1}^0\mathcal E_t(b,1)\dd t.
		\end{equation}
		
	\end{lem}
	
	\begin{proof}
		At time zero, $B_{1/2}^\Sigma(p)$ maps into $B_1(b)$. The graphical
		observation gives a compact disk $D$, parametrized over $\overline B_d^n$,
		with $d=c(n,k)/(1+K)$, slope at most one, and image in $B_{1/4}(b)$.
		We shrink $d$ so that this graph extends smoothly beyond its boundary.
		Use its terminal labels in the normal parametrization. On the
		curvature-controlled region the normal speed is at most $\sqrt n K$.
		A first-exit argument therefore keeps $F_t(D)$ in $B_{1/2}(b)$ for
		$-\tau\le t\le0$, where $\tau=c(n,k)d^2\le1$.
		
		In the fixed graph coordinates on $D$,
		\[
		\partial_t(g_t)_{ij}=-2\langle\HH_t,(A_t)_{ij}\rangle,
		\qquad \partial_t\dd\mu_t=-|\HH_t|^2\dd\mu_t.
		\]
		Hence $|\partial_tg_t|_{g_t}\le2\sqrt n K^2$, and $g_t$ is uniformly
		equivalent to the Euclidean metric on $B_d^n$. The volume density
		and its logarithmic time derivative are controlled as well.
		By \eqref{eq:power-evolution}, $u=|A_t|^n$ satisfies
		\[
		(\partial_t-\Delta_{g_t})u\le C(n,k)K^2u.
		\]
		The interior parabolic $L^1$ mean-value inequality on this fixed
		coordinate cylinder yields
		\begin{equation}\label{eq:patch-meanvalue}
			a(p)^n\le C(n,k,K)
			\int_{-\tau}^0\int_D |A_t|^n\dd\mu_t\dd t.
		\end{equation}
		Here the $L^1$ version follows from the usual $L^2$ Moser estimate
		by interpolation on nested cylinders. Its constants require only
		the metric comparability and the bounds just obtained, not spatial
		derivatives of the metric. This is the bounded-potential mean-value
		step used in \cite[Appendix, equations~(5.4)--(5.5)]{Ding}.
		Since $D\subset F_t^{-1}(B_1(b))$, \eqref{eq:materialenergy} proves
		\eqref{eq:meanvalue}.
		
		The same coordinate argument proves \eqref{eq:patch-meanvalue} for
		any compact terminal graph disk of slope at most one transported
		normally for a fixed positive backward time, provided the curvature
		is bounded on that patch. The constant then also depends on the graph
		radius and the time length. This patch version does not require control of other
		sheets in the same ambient ball.
	\end{proof}
	
	\begin{lem}\label{lem:intrinsic}
		If \eqref{eq:energy} is finite, then $|A|\to0$ at intrinsic infinity.
		In particular, $|A|$ is bounded on $\Sigma$.
	\end{lem}
	
	\begin{proof}
		Otherwise, there are intrinsically escaping points $p_j$ with
		$a(p_j)\ge\varepsilon>0$. On the compact closed intrinsic unit ball
		about $p_j$, maximize $(1-\dist_\Sigma(p_j,q))a(q)$. If $q_j$ is a
		maximizer, put $Q_j=a(q_j)$ and $s_j=1-\dist_\Sigma(p_j,q_j)$. Then
		\[
		Q_j\ge\varepsilon,\qquad s_jQ_j\ge\varepsilon,
		\qquad a\le2Q_j\quad\text{on }B_{s_j/2}^\Sigma(q_j).
		\]
		After dilation by $Q_j$, the center curvature is one and the
		curvature is at most two on an intrinsic ball of radius at least
		$\varepsilon/2$. The rescaled translation speed is at most
		$\varepsilon^{-1}$.
		
		Choose a compact terminal graph disk $D_j$ inside the rescaled
		intrinsic ball of radius $\varepsilon/8$, with graph radius depending
		only on $n,k,\varepsilon$. In the stationary rescaled metric, the
		normal reparametrizing flow has speed at most $\varepsilon^{-1}$.
		Thus, for a fixed $\tau_\varepsilon>0$ sufficiently small, its images
		of the labels of $D_j$ stay in the intrinsic ball of radius
		$\varepsilon/4$ for $-\tau_\varepsilon\le t\le0$.
		The curvature on the resulting normal patch is bounded by two.
		The patch estimate \eqref{eq:patch-meanvalue} gives
		\[
		1\le C(n,k,\varepsilon)
		\int_{-\tau_\varepsilon}^0\int_{D_j}
		|\widehat A_{j,t}|^n\dd\widehat\mu_{j,t}\dd t.
		\]
		Changing labels back to the stationary translator, and then undoing
		the dilation, bounds the right-hand side by
		\[
		C(n,k,\varepsilon)\tau_\varepsilon
		\int_{B_2^\Sigma(p_j)}a^n\dd\mu.
		\]
		Indeed, $q_j\in B_1^\Sigma(p_j)$ and the rescaled intrinsic radius
		$\varepsilon/4$ corresponds to radius $\varepsilon/(4Q_j)\le1/4$
		before dilation. The last integral tends to zero by integrability
		on intrinsic tails, a contradiction. Boundedness follows from
		completeness and compactness of closed intrinsic balls.
	\end{proof}
	
	\subsection{Small-energy regularity}
	
	We give a compact-patch proof so that the estimate also applies before
	properness has been established. It is the spatially critical version
	of the point-picking argument in \cite[Theorem~4.1]{Ding}.
	
	\begin{lem}\label{lem:eps}
		There are dimensional constants $\varepsilon_*,C_*>0$ such that if
		\begin{equation}\label{eq:smallenergy}
			\sup_{-R^2\le t\le0}\mathcal E_t(b,R)<\varepsilon_*,
		\end{equation}
		then $a(q)\le C_*/R$ for $(q,t)\in\mathcal P_{R/2}(b)$.
	\end{lem}
	
	\begin{proof}
		The assertion is immediate if $\mathcal P_R(b)$ is empty. Otherwise put
		\[
		d(q,t)=\min\{R-|X_t(q)-b|,\sqrt{t+R^2}\},
		\qquad S=\sup_{\mathcal P_R(b)}d(q,t)a(q).
		\]
		Lemma~\ref{lem:intrinsic} makes $S$ finite. If $S\ge8$, choose
		$(q_*,t_*)$ with $d_*Q\ge S/2$, where $d_*=d(q_*,t_*)$ and
		$Q=a(q_*)$. In the backward cylinder of radius $d_*/4$ centered
		at $(X_{t_*}(q_*),t_*)$, the spatial margin in $\mathcal P_R(b)$
		is at least $3d_*/4$, while
		\[
		\sqrt{t+R^2}\ge
		\sqrt{t_*+R^2-d_*^2/16}\ge\sqrt{15}\,d_*/4.
		\]
		Thus $d(q,t)\ge d_*/2$ and
		$a(q)\le2S/d_*\le4Q$ there. Since $d_*Q\ge4$, the same bound
		holds on the backward cylinder of radius $1/Q$.
		
		Rescale this cylinder by
		\[
		\widehat X_\tau(q)
		=Q\bigl(X_{t_*+\tau/Q^2}(q)-X_{t_*}(q_*)\bigr),
		\qquad -1\le\tau\le0.
		\]
		Its curvature is at most four and its terminal center curvature
		is one. Critical spatial curvature integrals are unchanged by
		this dilation. Lemma~\ref{lem:meanvalue}, applied with $K=4$, gives
		\[
		1\le C(n,k,4)\int_{-1}^0\widehat{\mathcal E}_\tau(0,1)\dd\tau
		<C(n,k,4)\varepsilon_*.
		\]
		The last inequality holds because every rescaled slice lies in the
		original cylinder. Choosing $\varepsilon_*<C(n,k,4)^{-1}$ is a
		contradiction. Hence $S<8$. On $\mathcal P_{R/2}(b)$ we have
		$d(q,t)\ge R/2$, so one may take $C_*=16$.
	\end{proof}
	
	\subsection{Residence time and anisotropic decay}
	
	\begin{prop}\label{prop:anisotropic}
		There is a constant $C$, depending on the immersion, such that
		\begin{equation}\label{eq:anisotropic}
			a\le C(1+\rho+\sqrt{|z|})^{-1-\gamma},
			\qquad \gamma=\frac1n.
		\end{equation}
	\end{prop}
	
	\begin{proof}
		Define the extrinsic tail energy
		\[
		\mathcal T(s)=\int_{\{r\ge s\}}a^n\dd\mu.
		\]
		Integrability gives $\mathcal T(s)\to0$ as $s\to\infty$, without
		requiring properness. Fix $p$, set
		$S_p=\rho(p)+\sqrt{|z(p)|}$ and $b=X(p)$, and take
		$R=c_1S_p$ with a fixed $0<c_1\le1/8$.
		
		If $(q,t)\in\mathcal P_R(b)$, then
		\[
		|x'(q)-x'(p)|\le R,\qquad
		|z(q)-z(p)|\le R+R^2.
		\]
		If $\rho(p)\ge\sqrt{|z(p)|}$, then
		$R\le2c_1\rho(p)$ and $r(q)\ge\rho(q)\ge S_p/4$.
		Otherwise, write $h=\sqrt{|z(p)|}\ge S_p/2$. For $h\ge1$,
		\[
		R+R^2\le2c_1h+4c_1^2h^2
		\le h/4+h^2/16\le h^2/2,
		\]
		so $r(q)\ge|z(q)|\ge h^2/2\ge S_p^2/8$.
		Consequently, for sufficiently large $S_p$,
		\begin{equation}\label{eq:tail-smallness}
			\sup_{-R^2\le t\le0}\mathcal E_t(b,R)
			\le\mathcal T(S_p/8)\longrightarrow0.
		\end{equation}
		Lemma~\ref{lem:eps} therefore gives $a\le C_*/R$ on
		$\mathcal P_{R/2}(b)$.
		
		Put $\ell=R/2$. For each fixed $q$, the condition
		$X_t(q)\in B_\ell(b)$ is
		\[
		|x'(q)-x'(p)|^2+\bigl(z(q)-z(p)+t\bigr)^2<\ell^2.
		\]
		Its set of times is empty or an interval of length at most $2\ell$.
		Tonelli's theorem gives the residence-time estimate
		\begin{align}
			\int_{-\ell^2}^0\mathcal E_t(b,\ell)\dd t
			&=\int_\Sigma a(q)^n
			\int_{-\ell^2}^0\one_{\{|X_t(q)-b|<\ell\}}\dd t\dd\mu(q)
			\notag\\
			&\le2\ell\Lambda.\label{eq:occupation}
		\end{align}
		For the present cylinder, only labels with $r(q)\ge S_p/8$
		contribute, so the last bound also holds with $\Lambda$ replaced
		by $\mathcal T(S_p/8)$.
		
		Now set
		\[
		\widetilde X_\tau
		=\ell^{-1}(X_{\ell^2\tau}-b),\qquad -1\le\tau\le0.
		\]
		On its unit cylinder, $|\widetilde A|=\ell a\le C_*/2$.
		Moreover, $\dd\widetilde\mu=\ell^{-n}\dd\mu$ and
		$\dd\tau=\ell^{-2}\dd t$, whence
		\begin{equation}\label{eq:scaled-occupation}
			\int_{-1}^0\widetilde{\mathcal E}_\tau(0,1)\dd\tau
			=\ell^{-2}\int_{-\ell^2}^0\mathcal E_t(b,\ell)\dd t
			\le\frac{2\mathcal T(S_p/8)}{\ell}.
		\end{equation}
		Applying Lemma~\ref{lem:meanvalue} with the fixed bound $K=C_*/2$
		therefore yields
		\[
		\ell^n a(p)^n
		\le\frac{C\mathcal T(S_p/8)}{\ell},
		\qquad
		a(p)^n\le C\mathcal T(S_p/8)S_p^{-n-1}.
		\]
		In particular, $a(p)=o(S_p^{-1-1/n})$ as $S_p\to\infty$.
		On the remaining region $S_p\le S_0$, the global curvature bound
		from Lemma~\ref{lem:intrinsic} permits us to increase $C$ and obtain
		\eqref{eq:anisotropic}. This last step does not use properness.
	\end{proof}

	\section{Geometry of the ends}\label{sec:ends}
	
	We keep the unit-speed normalization and put $m=n-1$.
	
	\subsection{Properness}
	
	\begin{lem}\label{lem:proper}
		The immersion is proper, and $r$ has no critical point outside
		a sufficiently large ambient ball.
	\end{lem}
	
	\begin{proof}
		By \eqref{eq:translator}, $|V^\perp|=|\HH|\le\sqrt n\,a$.
		Write $D_0=1+\rho+\sqrt{|z|}$.
		Proposition~\ref{prop:anisotropic} yields
		\[
		|A|\,|X^\perp|
		\le \rho a+\sqrt n\,|z|a^2
		\le C D_0^{-\gamma}+C D_0^{-2\gamma}.
		\]
		This tends to zero at extrinsic infinity. On intrinsically
		escaping sequences with bounded $r$, it tends to zero by
		Lemma~\ref{lem:intrinsic}. Thus the Hessian identity
		\[
		\nabla_\Sigma^2 r^2=2g_\Sigma+2\langle X,A\rangle
		\]
		gives $\nabla_\Sigma^2r^2\ge g_\Sigma$ outside a fixed intrinsic
		ball of radius $D$ about some point $p_0$.
		
		Let $\sigma$ be a unit-speed minimizing geodesic from $p_0$ to
		$p$, of length $s$. Along the part with parameter in $[D,s]$,
		the second derivative of $r^2\circ\sigma$ is at least one.
		Its first derivative at $D$ is bounded below uniformly, since
		$B_D^\Sigma(p_0)$ has compact closure. Integrating twice gives
		\[
		r(p)^2\ge \tfrac12(s-D)^2-C(s-D)
		\qquad(s\ge D).
		\]
		Integrating once gives $(r^2\circ\sigma)'(s)\ge s-D-C$.
		These estimates prove properness and exclude critical points
		at large intrinsic distance. An intrinsic compact set has bounded
		ambient image, so this also excludes critical points outside a
		sufficiently large ambient ball.
	\end{proof}
	
	\subsection{Graphs on horizontal levels}
	
	For sufficiently large $|h|$, the level $z^{-1}(h)$ is regular.
	Let $\Gamma_h$ be one connected component, equipped with the
	proper horizontal immersion $X-hV$ into
	\[
	\mathcal H_V:=\{w\in\mathbb R^{n+k}:\langle w,V\rangle=0\}.
	\]
	Its induced metric is complete. At $p\in\Gamma_h$, set
	\[
	T=dX_p(T_p\Sigma),\qquad N=T^\perp,\qquad
	E=dX_p(T_p\Gamma_h),\qquad
	\xi=\frac{V^\top}{|V^\top|}.
	\]
	Thus $N$ is the normal space of $\Sigma$, and
	$T=E\oplus\mathbb R\xi$. Write $P_L$ for orthogonal
	projection onto $L$. Since $\eta\perp E$ and $T=E\oplus\mathbb R\xi$, we have
	$P_T\eta=\langle\eta,\xi\rangle\xi$. Hence
	\[
	|P_N\eta|^2=|\eta|^2-|\langle\eta,\xi\rangle|^2.
	\]
	Moreover, $\eta\perp V$, so the Cauchy--Schwarz inequality gives
	\begin{align*}
		|\langle\eta,\xi\rangle|^2
		=|\langle\eta,\xi-\langle\xi,V\rangle V\rangle|^2
		\le|\eta|^2\bigl(1-\langle\xi,V\rangle^2\bigr)
		=|\eta|^2\bigl(1-|V^\top|^2\bigr).
	\end{align*}
	Here we used $|\xi|=|V|=1$ and
	$\langle\xi,V\rangle=|V^\top|$. Substituting yields
	\[
	|P_N\eta|^2\ge |V^\top|^2|\eta|^2.
	\]
	Let $A_{\Gamma_h}$ be the second fundamental form of
	$\Gamma_h$ in $\mathcal H_V$. Since
	$P_NA_{\Gamma_h}(U,W)=A(U,W)$ for $U,W\in T_p\Gamma_h$,
	and $|V^\top|=|\nabla z|$, we obtain
	\begin{equation}\label{eq:sectionA}
		|A_{\Gamma_h}|\le\frac{|A|}{|\nabla z|}.
	\end{equation}

	\begin{lem}\label{lem:slicegraphs}
		For all sufficiently large $|h|$, the horizontal immersion of
		every component of $z^{-1}(h)$ parametrizes an entire graph over
		a horizontal $m$-plane. Its tangent planes converge at horizontal
		infinity to a single linear plane $P$. The graph over $P$ has
		slope at most $C|h|^{-\gamma/2}$, and its graph gradient tends
		to zero at infinity.
	\end{lem}
	
	\begin{proof}
		Fix a component $\Gamma$ at such a height. Since
		$2\rho |A_\Gamma|\le C(\rho+\sqrt{|h|})^{-\gamma}$ by
		\eqref{eq:anisotropic} and \eqref{eq:sectionA}, we have
		\[
		\nabla_\Gamma^2\rho^2=2g_\Gamma+2\langle x',A_\Gamma\rangle
		\ge g_\Gamma .
		\]
		The proper function $\rho^2$ attains its minimum at a point $q_0$.
		Along any unit-speed minimizing geodesic from $q_0$, it satisfies
		$\rho(s)^2\ge\rho(q_0)^2+s^2/2$, by integrating its second
		derivative bound and using the zero initial derivative. Along
		that geodesic the tangent projection varies by at most
		\begin{equation}\label{eq:slicetilt}
			C\int_0^\infty(\sqrt{|h|}+s)^{-1-\gamma}\dd s
			\le C|h|^{-\gamma/2}.
		\end{equation}
		In particular, composing $x'$ with projection onto
		$dX_{q_0}(T_{q_0}\Gamma)$ gives a local diffeomorphism with
		bounded inverse differential.
		Every finite-length base path lifts for its whole duration,
		since the lift has bounded length and the domain is complete.
		For a small base ball, lifting its radial segments from the
		points in the fiber over its center gives disjoint inverse
		sheets. Lifting the reverse segments accounts for all its
		preimages. Hence the projection is a covering. The domain is
		connected and the base is Euclidean, so the covering has one
		sheet.
		
		In the resulting graph coordinates $y$, we have $\rho\ge|y|$.
		The derivative of the tangent projection with respect to $y$
		has norm at most $C(1+|y|+\sqrt{|h|})^{-1-\gamma}$, since
		the graph has bounded slope and \eqref{eq:sectionA} holds.
		Integration along each base ray gives a limiting tangent plane
		on that ray. For $m\ge2$, points on a base sphere of radius $s$
		can be joined in that sphere by an arc of length at most $\pi s$.
		The tangent variation on such an arc is at most $Cs^{-\gamma}$.
		Letting $s$ tend to infinity shows that the ray limits agree.
		
		Suppose $m=1$. On $|z|$ sufficiently large the field
		\[
		Y=\frac{\nabla z}{|\nabla z|^2}
		\]
		has speed at most two and satisfies $Y(z)=1$. Its flow identifies
		the full slices at any two levels in the same high or low
		half-space. Indeed, along a trajectory the height is linear in
		time, and completeness and the speed bound extend the trajectory
		over any such finite height change. The flow is a diffeomorphism
		of the slices, with inverse given by the opposite time. For a
		fixed change of height its displacement under $X$ is bounded,
		so each of the two rays of a component maps, sufficiently far
		out, into one of the two rays of the target graph. The inverse
		flow shows that the two rays are mapped to different rays.
		Along these trajectories the full tangent projection varies by
		at most the integral of $C|A||Y|$, which tends to zero as the
		starting horizontal radius tends to infinity. The slice tangent
		projection is
		\begin{equation}\label{eq:sliceprojector}
			P_E=P_T-\frac{(P_TV)\otimes(P_TV)}{|P_TV|^2}.
		\end{equation}
		Its change also tends to zero, since the denominator is uniformly
		bounded away from zero along the flow. Thus the unordered pair
		of ray limits is the same at all identified levels. At a level
		$h'$ in the same half-space both limits are within
		$C|h'|^{-\gamma/2}$ of the tangent plane at the minimum of $\rho^2$
		by \eqref{eq:slicetilt}. Sending $|h'|$ to infinity shows that
		the two ray limits coincide.
		
		In either case integration from $|y|$ to infinity along rays
		bounds the difference of the tangent projection from its limit
		by $C(1+|y|+\sqrt{|h|})^{-\gamma}$. All tangent planes are
		within $C|h|^{-\gamma/2}$ of $P$ by \eqref{eq:slicetilt}.
		Projection onto $P$ is therefore a diffeomorphism by the
		same covering argument. The slope and gradient statements
		follow from these tangent estimates.
	\end{proof}
	
	\subsection{Pairing the upper and lower graphs}
	
	\begin{prop}\label{prop:ends}
		There exist $Z,B>0$ and a finite integer $N\ge1$ with the following
		properties. The components of $\{z\ge Z\}$ and $\{z\le-Z\}$ admit
		parameterizations
		\[
		F_i^+:P_i^+\times[Z,\infty)\longrightarrow\Sigma,
		\qquad
		F_j^-:P_j^-\times(-\infty,-Z]\longrightarrow\Sigma,
		\quad i,j=1,\ldots,N,
		\]
		each a diffeomorphism onto its parameter component. Here $P_i^\pm$
		are horizontal $m$-planes, $m=n-1$. In either parameterization,
		writing its plane as $P$, the ambient immersion has the form
		\begin{equation}\label{eq:verticalgraph}
			X\circ F(y,z)=y+zV+u(y,z),\qquad y\in P,\qquad
			u(y,z)\in (P\oplus\R V)^\perp ,
		\end{equation}
		with bounded slope and $D_yu\to0$ at horizontal infinity at each
		fixed height.
		
		There is also a finite family of slab parameterizations
		\[
		F_\alpha^0:T_\alpha\times[-Z,Z]\longrightarrow\Sigma,
		\qquad \alpha\in\mathcal A,
		\]
		where $T_\alpha$ is a connected component of
		$\{y\in P_\alpha:|y|>B\}$. Each has the same graphical form
		\eqref{eq:verticalgraph}, with bounded slope. There are indices
		$i_+(\alpha),i_-(\alpha)$ such that
		\begin{gather}
			P_\alpha=P_{i_+(\alpha)}^+=P_{i_-(\alpha)}^-,\notag\\
			F_\alpha^0(y,Z)=F_{i_+(\alpha)}^+(y,Z),\qquad
			F_\alpha^0(y,-Z)=F_{i_-(\alpha)}^-(y,-Z).
			\label{eq:graph-interface-matching}
		\end{gather}
		These graphs agree smoothly across the interfaces. The slab pieces
		are disjoint in $\Sigma$, relatively open in $\{|z|\le Z\}$, and
		their complement $K_{\mathrm{sl}}$ in that slab is compact.
		All disjointness and counting statements concern the parameter
		manifold; different ambient images may intersect. 
	\end{prop}
	
	\begin{proof}
		\smallskip\noindent\emph{Step 1: the complete height flow and the
			upper and lower graph coordinates.}
		The height is unbounded above. An attained maximum would have
		$\nabla z=0$ and $\Delta z=1$ by \eqref{eq:height}. If a finite
		supremum were unattained, a maximizing sequence would leave
		every intrinsic compact set. The complete bounded vector field
		$\nabla z$ moves each point intrinsic distance at most one over
		one unit of time. On trajectories from sufficiently far out,
		$|\nabla z|^2\ge1/2$ by Lemma~\ref{lem:intrinsic}. Along these
		trajectories $z$ increases by at least $1/2$ in one unit of time,
		which also contradicts the finite supremum.
		
		Choose a nonempty compact set $K$ outside which
		$|\nabla z|\ge1/2$. Extend $Y=\nabla z/|\nabla z|^2$ from outside
		$K$ to a smooth bounded vector field on $\Sigma$ with $Y(z)\ge0$.
		For instance, multiply the formula by a smooth function of
		$|\nabla z|^2$ that equals one for $|\nabla z|^2\ge1/4$ and
		vanishes near zero. Write $\Phi_t$ for its complete flow.
		Choose $Z>\sup_K|z|$ sufficiently large for Lemma~\ref{lem:slicegraphs}.
		The flow identifies components at different heights within each
		of $z\ge Z$ and $z\le-Z$. Along a fixed finite height change
		we have $|X(\Phi_t(q))-X(q)|\le2|t|$. Formula
		\eqref{eq:sliceprojector} and the integral bound for $C|A||Y|$
		along the trajectory show that the limiting tangent plane is
		preserved. This holds for every fixed height change, so each
		family of slice components has one fixed limiting $P$.
		By Lemma~\ref{lem:slicegraphs}, projection onto $P$ is a
		diffeomorphism on each slice in that family. Thus on the entire
		upper or lower family the map
		\[
		p\longmapsto\bigl(\pi_P X(p),z(p)\bigr)
		\]
		is bijective onto $P\times[Z,\infty)$ or
		$P\times(-\infty,-Z]$. It is a local diffeomorphism because the
		slice tangent space projects invertibly onto $P$ and $dz\ne0$.
		Its inverse supplies the jointly smooth parameterization $F_i^\pm$.
		For $Z$ sufficiently large, the slice tangent space is uniformly
		close to $P$ and $\xi=V^\top/|V^\top|$ is uniformly close to $V$.
		Consequently the full tangent space is uniformly close to
		$P\oplus\R V$, so these graph slopes are uniformly bounded.
		
		\smallskip\noindent\emph{Step 2: finiteness of the slice components.}
		Put $\Gamma_\pm=z^{-1}(\pm Z)$. We first justify finiteness of
		their components; properness alone would not give this conclusion.
		Let $\Gamma$ be a component of $\Gamma_+$ and consider
		$\mathcal S=\bigcup_{t\in\R}\Phi_t(\Gamma)$. Suppose that
		$\mathcal S\cap K=\varnothing$. Then $Y(z)=1$ throughout
		$\mathcal S$, and the flow-box theorem makes $\mathcal S$ open.
		It is also closed. Indeed, if $p_j\in\mathcal S$ and $p_j\to p$,
		then $\Phi_{Z-z(p_j)}(p_j)\in\Gamma$. Continuity of the complete
		flow and closedness of $\Gamma$ imply
		$\Phi_{Z-z(p)}(p)\in\Gamma$, hence $p\in\mathcal S$.
		Connectedness would force $\mathcal S=\Sigma$, contradicting the
		choice of a nonempty $K$. Thus some trajectory from $\Gamma$
		meets $K$. Since $Y(z)\ge0$ globally and $Z>\sup_K z$, that
		meeting occurs in backward time. Up to its first meeting with $K$,
		the height changes at unit speed and $|Y|\le2$. Its duration is
		at most $Z-\inf_K z<2Z$, so its starting point is within intrinsic
		distance $4Z$ of $K$.
		
		Every component of $\Gamma_+$ therefore meets the compact intrinsic
		closed $4Z$-neighborhood of $K$. If there were infinitely many
		components, points in these intersections would have an accumulation
		point in the regular level $\Gamma_+$. A sufficiently small submersion
		chart at that point has a connected level slice, so all sufficiently
		nearby points belong to the same global component, a contradiction.
		The same argument for $\Gamma_-$ uses a first meeting with $K$ in
		forward time. Denote the two finite numbers of components by $N_+$
		and $N_-$. These count parameter components, with multiplicity even
		if different images intersect.
		
		\smallskip\noindent\emph{Step 3: pairing the far tails and counting
			the half-space pieces.}
		The upper slice is nonempty by the unboundedness of $z$ above,
		and each of its components is an entire graph and has points with
		arbitrarily large $\rho$. Write $\rho_K=\max_K\rho$. If
		$p\in\Gamma_+$ and $\rho(p)>\rho_K+4Z+1$, the whole segment
		$\Phi_t(p)$, $-2Z\le t\le0$, avoids $K$. Otherwise, before its
		first meeting with $K$ its length would be at most $4Z$, whereas
		the horizontal radius, a $1$-Lipschitz function, would have to
		decrease by more than $4Z$. This is impossible. Consequently
		\begin{equation}\label{eq:slab-crossing}
			F(p):=\Phi_{-2Z}(p)\in\Gamma_-,\qquad
			|X(F(p))-X(p)|\le4Z.
		\end{equation}
		This also proves that $\Gamma_-$ is nonempty. Likewise
		$G(q):=\Phi_{2Z}(q)\in\Gamma_+$ for sufficiently far
		$q\in\Gamma_-$. Wherever both crossings are sufficiently far,
		$G\circ F=\mathrm{id}$ and $F\circ G=\mathrm{id}$ by uniqueness
		of the complete flow. This is not a claimed diffeomorphism of
		the whole slices through the compact exceptional region.
		
		On each slice graph, remove the closed base disk $|y|\le L$.
		Its remaining connected pieces are the tails: there are
		$\kappa_m=1$ per graph when $m\ge2$, and $\kappa_1=2$ when $m=1$.
		Let $\mathcal T_\pm$ be the finite sets of tail labels. Increasing
		$L$ restricts each tail without changing its label.
		
		For sufficiently far points in a given upper tail, $F$ is defined
		and its image lies in one lower tail. To check this, the central
		base disks of radius $L$ on the finitely many lower slice graphs
		have a compact union. The bound \eqref{eq:slab-crossing} makes the
		image avoid that union once the starting $|y|$ is sufficiently
		large. The image of the connected far upper tail is connected,
		so it lies in one component of the lower complement. The resulting
		label is unchanged by further increasing the starting threshold.
		Thus $F$ induces a map $F_\#: \mathcal T_+\to\mathcal T_-$.
		Similarly $G$ induces $G_\#: \mathcal T_-\to\mathcal T_+$.
		
		These label maps are inverse, without needing the image of an
		entire tail to equal an entire tail. Fix $\alpha\in\mathcal T_+$
		and choose $p_j$ in that tail with $|y(p_j)|\to\infty$. Then
		$q_j=F(p_j)$ escapes to horizontal infinity in the lower tail
		$F_\#\alpha$. Its target base radius also tends to infinity,
		because bounded base disks on the finitely many lower graphs have
		bounded images. For large $j$, the point
		$G(q_j)=p_j$ belongs to the upper tail $G_\#F_\#\alpha$.
		Hence $G_\#F_\#\alpha=\alpha$. Reversing the roles proves
		$F_\#G_\#=\mathrm{id}$. We conclude that
		\begin{equation}\label{eq:balanced-graph-count}
			\kappa_m N_+=|\mathcal T_+|=|\mathcal T_-|
			=\kappa_m N_-,\qquad N_+=N_-.
		\end{equation}
		In particular, in dimension two the equality first obtained is
		$2N_+=2N_-$. The two tails of one upper graph may pair with tails
		of two different lower graphs; no pairing of whole graphs is asserted.
		
		Finally, along a crossing from points tending to horizontal infinity,
		$\rho\ge\rho(p)-4Z\to\infty$ uniformly. The variation of the full
		tangent projection is at most $C\int |A||Y|\dd t\to0$.
		Formula~\eqref{eq:sliceprojector}, whose denominator is at least
		$1/4$, gives the same conclusion for the slice tangent projections.
		Paired tails therefore have the same limiting horizontal plane $P$.
		Since every slice graph has one limiting $P$ on all its tails,
		\eqref{eq:balanced-graph-count} also holds separately for each $P$.
		
		\smallskip\noindent\emph{Step 4: constructing a single slab graph
			on each paired tail.}
		Fix a paired tail $\alpha$ with horizontal plane $P=P_\alpha$.
		Let $q_i(y)=F_{i_+(\alpha)}^+(y,Z)$ be its upper slice point.
		On a sufficiently far source tail define
		\[
		T_\alpha(y,z)=\Phi_{z-Z}(q_i(y)),\qquad
		\Psi_{\alpha,z}(y)=\pi_P X(T_\alpha(y,z)),\qquad -Z\le z\le Z.
		\]
		Choose one source threshold $L_0$ for all finitely many tails, so
		that these crossings avoid $K$ and their slice tangent spaces are
		uniformly close to $P$, for all $|y|>L_0$ and $z\in[-Z,Z]$.
		Uniformity follows from $\rho\ge\rho(q_i(y))-4Z\to\infty$ and
		the tangent-variation estimate in Step 3. The displacement bound is
		\begin{equation}\label{eq:slabmap}
			|\Psi_{\alpha,z}(y)-y|\le4Z .
		\end{equation}
		The flow differential identifies the tangent spaces of the level
		sets, and projection of the transported slice tangent space onto
		$P$ is invertible. Thus $D_y\Psi_{\alpha,z}$ is invertible. Its
		determinant is positive by continuity in $z$, since
		$\Psi_{\alpha,Z}=\mathrm{id}$.
		
		Take $B>L_0+4Z+1$ and a target $\eta$ in the corresponding
		component of $\{|\eta|>B\}$. The closed ball
		$\overline B_{4Z+1}(\eta)$ lies in the source tail domain, and
		every preimage of $\eta$ within that source tail lies in
		$B_{4Z}(\eta)$ by \eqref{eq:slabmap}. On the boundary of the
		larger ball, the homotopy
		$y+t(\Psi_{\alpha,z}(y)-y)$ avoids $\eta$, for $0\le t\le1$.
		Its degree is therefore the identity degree, namely one. All
		preimages have positive local degree, so there is exactly one.
		Write this inverse as $y=\psi_\alpha(\eta,z)$. The map
		$(y,z)\mapsto(\Psi_{\alpha,z}(y),z)$ has invertible block
		triangular differential; the inverse function theorem makes
		$\psi_\alpha$ jointly smooth. Set
		\[
		F_\alpha^0(\eta,z)=T_\alpha(\psi_\alpha(\eta,z),z).
		\]
		It satisfies $\pi_P X(F_\alpha^0(\eta,z))=\eta$ and has height
		$z$, giving the slab graph. Distinct source tails give disjoint
		parameter pieces, since the height flow is injective.
		
		\smallskip\noindent\emph{Step 5: matching the interfaces and
			controlling the slab remainder.}
		At $z=Z$, the inverse is $\psi_\alpha(\eta,Z)=\eta$, so the upper
		identity in \eqref{eq:graph-interface-matching} follows.
		At $z=-Z$, the transported point lies on the paired lower
		component and projects to $\eta$. The lower slice is a single
		entire graph over $P$, so this point is
		$F_{i_-(\alpha)}^-(\eta,-Z)$. This proves the lower identity.
		
		On these far pieces, the slice tangent plane is close to $P$ and
		$\xi$ is close to $V$ by \eqref{eq:height}. Projection onto
		$P\oplus\R V$ therefore has uniformly bounded inverse differential.
		This proves bounded slopes. Across either interface, the adjoining
		graphs are local inverses of the same projection at the same
		parameter point, so they coincide smoothly on a collar of the
		interface. In particular there is no artificial seam boundary.
		
		Finally, a slab point with large $\rho$ flows to height $Z$ within
		distance $4Z$.
		Since the upper slice graphs are finite in number and the
		images of their bounded closed base disks are compact, the
		upper endpoint has large $|y|$. Formula~\eqref{eq:slabmap} makes
		the slab point's projected coordinate large as well; the inverse
		constructed in Step 4 then places it in the corresponding slab
		graph. Thus no sequence in the slab complement can have
		$\rho\to\infty$. The slab graphs are relatively open by their
		joint local inverse construction, including at $z=\pm Z$.
		Their complement is therefore closed, has bounded $\rho$ and
		$|z|\le Z$, and is compact by properness of $X$.
	\end{proof}

	\subsection{Exterior coverings and a fixed compact core}
	
	\begin{lem}\label{lem:exterior-cover}
		There exist $R_0>0$, finitely many pairwise disjoint connected open
		sets $E_1,\ldots,E_s\subset\Sigma$, and fixed vertical $n$-planes
		$Q_i=P_i\oplus\R V$ such that
		\[
		\pi_i:=\pi_{Q_i}\circ X:E_i\longrightarrow
		D_i:=\{\xi\in Q_i:|\xi|>R_0\}
		\]
		is a proper finite covering of degree $d_i$. Its local graph slopes
		are uniformly bounded. The complement
		$K_0=\Sigma\setminus\bigcup_iE_i$ is compact. Put $q_i=|\pi_i|$.
		For every $T>R_0$, the set
		\begin{equation}\label{eq:compact-truncated-core}
			K(T)=\Sigma\setminus\bigcup_{i=1}^s\{p\in E_i:q_i(p)>T\}
		\end{equation}
		is compact, and $dq_i\ne0$ on $E_i$.
	\end{lem}
	
	\begin{proof}
		Use the parameterizations of Proposition~\ref{prop:ends}. Choose
		\[
		R_0>1+\max\left\{\sqrt{B^2+Z^2},\ \max_{K_{\mathrm{sl}}}|X|\right\},
		\]
		omitting the second term if $K_{\mathrm{sl}}$ is empty. In every
		upper, lower and slab graph retain the part with
		$q=\sqrt{|y|^2+z^2}>R_0$. At $z=\pm Z$, retained points satisfy
		$|y|>\sqrt{R_0^2-Z^2}>B$. Thus the interface identities
		\eqref{eq:graph-interface-matching} identify their parameter points
		and their projections smoothly. The retained union $U$ is open in
		$\Sigma$: it is open inside each height region, and the matching
		graph collars make it open also across $z=\pm Z$.
		
		Each retained graph piece is connected. For an upper or lower piece,
		its base is a half-space outside a ball and is connected because
		$n\ge2$; for a slab tail its base is an exterior or half-line with
		a continuously varying radial threshold. There are finitely many
		pieces, hence finitely many connected components $E_i$ of $U$.
		All interface pairings preserve $P$, so one fixed plane $Q_i$
		is associated to each component. On that component the piecewise
		coordinates are exactly the restriction of the single ambient
		projection $\pi_{Q_i}\circ X$. This projection is a local
		diffeomorphism with uniformly bounded inverse differential.
		
		We check its properness carefully. If $A\subset D_i$ is compact,
		there are $\delta>0$ and $M<\infty$ such that
		$R_0+\delta\le|\xi|\le M$ on $A$. A sequence in $\pi_i^{-1}(A)$
		has a subsequence in one of the finitely many graph pieces.
		In an upper or lower piece its base coordinates lie in a compact
		set in the closed half-space domain. In a slab piece they satisfy
		\[
		|y|\ge\sqrt{(R_0+\delta)^2-Z^2}>B,\qquad |y|\le M,
		\qquad |z|\le Z,
		\]
		and thus stay in a compact subset of that piece's coordinate
		domain. The chart therefore gives a convergent subsequence.
		Its limit remains in the retained union with $q>R_0$, and lies
		in the same connected component $E_i$. This proves properness.
		The image is open and closed in the connected $D_i$, hence is
		all of $D_i$. A proper local diffeomorphism is a covering; its
		discrete compact fibers are finite.
		
		For compactness of the omitted core, $\Sigma\setminus U$ is
		closed. Its upper and lower parts have bounded base coordinates,
		so their ambient images are bounded by continuity on finitely
		many compact coordinate sets. In a slab graph with $q\le R_0$,
		one has $|y|\le R_0$. Its upper interface values are bounded on
		that base disk, and bounded slope gives
		\[
		|u_\alpha^0(y,z)|\le
		|u_{i_+(\alpha)}^+(y,Z)|+2Z\sup|\partial_z u_\alpha^0|.
		\]
		Thus the ambient image of this part is bounded as well, even
		when $|y|\downarrow B$. The remaining $K_{\mathrm{sl}}$ is compact.
		Properness of $X$ now makes $K_0$ compact. The identical argument
		with $T$ in place of $R_0$ proves compactness of
		\eqref{eq:compact-truncated-core}. Finally, $q_i$ is the pullback
		of the Euclidean radius under a local diffeomorphism, so $dq_i\ne0$.
	\end{proof}

	In dimension two an exterior component $E_i$ may at this stage be a
	connected covering of an annulus of degree greater than one.
	For $n\ge3$ the exterior base is simply connected, so $d_i=1$.
	
	\begin{prop}[Single-valued graphical ends]
		\label{prop:single-graph-ends}
		Under the hypotheses of Lemma~\ref{lem:exterior-cover},
		assume $n\ge3$. Then each exterior component $E_i$ is
		diffeomorphic to
		\[
		D_i=Q_i\setminus\overline{B_{R_0}},
		\]
		and $X|_{E_i}$ is an embedding whose image is a single-valued
		graph over $D_i$.
	\end{prop}
	
	\begin{proof}
		By Lemma~\ref{lem:exterior-cover}, the map
		\[
		\pi_i=\pi_{Q_i}\circ X:E_i\longrightarrow D_i
		\]
		is a covering, and $E_i$ is connected. Since $D_i$ deformation
		retracts onto $S^{n-1}$ and $n\ge3$, the space $D_i$ is simply
		connected.
		
		Fix $p_0\in E_i$
		and put $\xi_0=\pi_i(p_0)$. For $\xi\in D_i$, lift a path from
		$\xi_0$ to $\xi$, starting at $p_0$, and denote its endpoint
		by $s(\xi)$. Simple connectedness and the homotopy lifting
		property imply that this endpoint is independent of the
		chosen path. Thus
		\[
		\pi_i\circ s=\mathrm{id}_{D_i}.
		\]
		Conversely, for any $p\in E_i$, connectedness supplies a path
		from $p_0$ to $p$. This path is the lift of its projection,
		so uniqueness of path lifting gives
		\[
		s(\pi_i(p))=p.
		\]
		Hence $\pi_i$ is bijective. Being a local diffeomorphism,
		it is therefore a global diffeomorphism, with inverse $s$.
		
		Define
		\[
		u_i(\xi)=\pi_{Q_i^\perp}X(s(\xi)).
		\]
		Then
		\[
		X(s(\xi))=\xi+u_i(\xi),\qquad \xi\in D_i.
		\]
		The function $u_i$ is smooth, and its slope is bounded by
		the bound in Lemma~\ref{lem:exterior-cover}. The map
		$\xi\mapsto\xi+u_i(\xi)$ is an embedding: orthogonal
		projection onto $Q_i$ is its continuous smooth inverse
		on its image. Consequently $X|_{E_i}$ is an embedding
		and parametrizes the asserted single-valued graph.
	\end{proof}
	
	\section{Graphical decay and vanishing vertical flux}\label{sec:flux}
	
	The argument in this section is motivated by the graphical barriers in
	\cite[Section~5]{Khan}. We use the same linear operator, with the actual
	graph coefficients, throughout each comparison. This also permits
	vector-valued graph functions and finite graphical coverings.
	
	\subsection{The exterior graphical description}
	
	Use the exterior components $E_i$, fixed planes $Q_i$ and proper
	finite covering projections $\pi_i$ of Lemma~\ref{lem:exterior-cover}.
	On one such component, suppress the index and write
	\[
	X=\pi+u,\qquad u=\pi_{Q^\perp}X:E\longrightarrow Q^\perp,
	\qquad Q=P\oplus\R V.
	\]
	The function $u$ is single-valued on the parameter set $E$, even
	when its expression over the base has several sheets. The coordinates
	$x=(y,z)$ on $Q$ and their coordinate vector fields are lifted through
	the local diffeomorphism $\pi$. These lifted vector fields commute,
	so the coordinate differentiations below are well defined on the cover.
	No injectivity of $X$ or degree-one hypothesis is used.
	
	Set
	\[
	q=\sqrt{|y|^2+z^2},\qquad \chi=q+z,\qquad
	S=1+|y|+\sqrt{|z|},\qquad m=n-1.
	\]
	The graph slope is bounded by Proposition~\ref{prop:ends}. The normal
	projection formula for a graph therefore gives
	\[
	|D^2u|\le C|A|,\qquad |u_z|\le C|\HH|\le C|A|.
	\]
	Since $\rho\ge|y|$, \eqref{eq:anisotropic} implies
	\begin{equation}\label{eq:graph-coarse-hessian}
		|D^2u|+|u_z|\le CS^{-1-\gamma}.
	\end{equation}
	At each fixed height, $D_yu$ tends to zero along every lifted outward
	horizontal ray. Integrating the horizontal Hessian along that ray gives
	\begin{equation}\label{eq:graph-coarse-gradient}
		|D_yu|\le C\int_{|y|}^\infty
		(1+t+\sqrt{|z|})^{-1-\gamma}\dd t
		\le CS^{-\gamma}.
	\end{equation}
	At $y=0$ any such ray may be used. In particular $|Du|\le CS^{-\gamma}$
	uniformly on all sheets, and $S^2\ge q$.
	Since $S^2\ge q$, increase the exterior cut radius so that
	$|Du|\le1$ on every remaining covering. Restrict $E_i$ to this
	larger exterior and replace the core by $K$ of the new cut radius,
	which is compact by Lemma~\ref{lem:exterior-cover}. Radial path
	lifting preserves connectedness of each restricted covering.
	Retain the notation $E_i,R_0$ for these restrictions. The ellipticity
	constants below can therefore be taken dimensional.
	
	\subsection{Area measures and the choice of boundary}
	
	\begin{lem}\label{lem:graph-measures}
		The finite graphical-cover decomposition and the compact core imply
		\[
		\mu\bigl(X^{-1}(B_r(b))\bigr)\le C_\Sigma r^n
		\qquad(b\in\R^{n+k},\ r>0).
		\]
		For an end of degree $d$ with $\|Du\|_{\mathrm{op}}\le L$, let
		$C_R=\pi^{-1}(\partial B_R)$, where the sphere is in the graph's
		base plane. For every nonnegative measurable function $f$ on this
		base sphere,
		\begin{equation}\label{eq:graph-boundary-measure}
			\int_{C_R}f\circ\pi\dd\sigma_g
			\le d(1+L^2)^{(n-1)/2}\int_{\partial B_R}f\dd S.
		\end{equation}
		In particular $|C_R|\le C d R^{n-1}$.
	\end{lem}
	
	\begin{proof}
		On end $E_i$, the area density satisfies
		$J_i=\sqrt{\det(I+(Du_i)^{\mathsf T}Du_i)}\le2^{n/2}$.
		Orthogonal projection maps $X^{-1}(B_r(b))\cap E_i$ into the base
		ball $B_r(\pi_i b)$. The area formula, counting at most $d_i$ sheets,
		therefore yields
		\[
		\mu\bigl(E_i\cap X^{-1}(B_r(b))\bigr)
		\le2^{n/2}d_i\omega_n r^n.
		\]
		Cover the compact parameter core by finitely many single-sheet local
		graph charts, each of slope at most one. Projection gives the same
		bound with $d_i=1$ on each chart, for every center and radius.
		Summing over the finite charts and ends proves the first assertion.
		Finite core area alone would not control small radii; this argument
		uses its finite local graph cover. The constant depends on the
		individual surface and the chosen decomposition.
		
		For the second assertion, restrict the graph differential to the
		$(n-1)$-dimensional tangent space of the base sphere. Its induced
		metric is $I+(Du|_{T\partial B_R})^{\mathsf T}
		(Du|_{T\partial B_R})$, whose eigenvalues are at most $1+L^2$.
		Thus its boundary Jacobian is at most $(1+L^2)^{(n-1)/2}$, proving
		\eqref{eq:graph-boundary-measure} after counting all $d$ sheets.
		Equivalently, if $\nu$ is the outward Euclidean unit normal to the
		base sphere and $J=\sqrt{\det g}$, the exact identities are
		\begin{equation}\label{eq:graph-conormal-measure}
			\dd\sigma_g=J\sqrt{g^{ab}\nu_a\nu_b}\dd S,
			\qquad
			\eta=\frac{g^{ab}\nu_b}{\sqrt{g^{cd}\nu_c\nu_d}}\partial_a.
		\end{equation}
		Here $\partial_a$ denotes the coordinate tangent vector on the graph.
	\end{proof}
	
	\begin{rem}
		Both estimates follow directly from the graphical structure. A bound
		for ambient ball volumes alone does not bound every ambient-sphere
		intersection. The cuts used below are lifts of spheres in the base
		plane, not intersections with ambient spheres. The earlier local
		regularity proof takes place on one compact graph patch and does not
		use the global area-ratio bound established here.
	\end{rem}
	
	\subsection{A barrier for the graphical operator}
	
	Write
	\[
	g_{ab}=\delta_{ab}+\langle u_a,u_b\rangle,\qquad
	(g^{ab})=(g_{ab})^{-1},\qquad
	L_u=g^{ab}\partial_{ab}+\partial_z.
	\]
	The translator system is
	\begin{equation}\label{eq:graph-translator-system}
		L_u u^\alpha=0,\qquad \alpha=1,\ldots,k.
	\end{equation}
	Indeed, $V=X_z-(0,u_z)$, so its normal projection equals
	$-P_{N\Sigma}(0,u_z)$. The translator equation says that the normal
	projection of $(0,g^{ab}u_{ab}+u_z)$ vanishes. Normal projection is
	injective on $\{0\}\times Q^\perp$, giving
	\eqref{eq:graph-translator-system}.
	
	\begin{lem}\label{lem:graph-barriers}
		Choose
		\[
		\frac14<\lambda<\frac12,\qquad
		\frac m4<\beta<\lambda m,
		\]
		and set $\phi=q^{-\beta}e^{-\lambda\chi}$. Suppose
		\[
		\mathscr L=g^{ab}\partial_{ab}+\partial_z+b^a\partial_a+c,
		\quad |g^{ab}-\delta^{ab}|=o(1),\quad |b|^2+|c|=o(q^{-1}).
		\]
		Then $\mathscr L\phi<0$ sufficiently far out. For any fixed
		$0<\alpha<1/4$, the function $h=(1+\chi)^{-\alpha}$ also satisfies
		$\mathscr Lh<0$ sufficiently far out. Both assertions are uniform
		under the stated uniform bounds.
	\end{lem}
	
	\begin{proof}
		For $L_{\mathrm e}=\Delta_{\R^n}+\partial_z$, direct calculation gives
		\begin{align}
			\frac{L_{\mathrm e}\phi}{\phi}
			&=\frac{\beta-\lambda m}{q}
			-\lambda(1-2\lambda)\frac\chi q
			+\frac{\beta(\beta-n+2)}{q^2}
			-\beta(1-2\lambda)\frac\chi{q^2}.
			\label{eq:graph-barrier-calculation}
		\end{align}
		Here $|D\chi|^2=2\chi/q$ and
		$L_{\mathrm e}\chi=(m+\chi)/q$. Moreover,
		\[
		\frac{|D^2\phi|}{\phi}\le C\frac{1+\chi}{q},\qquad
		\frac{|D\phi|}{\phi}\le\frac\beta q+
		\lambda\sqrt{\frac{2\chi}{q}}.
		\]
		The principal coefficient perturbation is
		$o(1)(1+\chi)/q$. Young's inequality gives
		\[
		\lambda|b|\sqrt{\frac{2\chi}{q}}
		\le\frac{\lambda(1-2\lambda)}4\frac\chi q+C|b|^2.
		\]
		All remaining perturbations are $o(q^{-1})$. The strictly negative
		$q^{-1}$ and $\chi/q$ terms in
		\eqref{eq:graph-barrier-calculation} prove the first assertion.
		
		For the auxiliary function,
		\[
		\frac{L_{\mathrm e}h}{h}
		=-\frac\alpha q\left[
		\frac{m+\chi}{1+\chi}
		-\frac{2(\alpha+1)\chi}{(1+\chi)^2}\right]
		\le-\frac{\alpha(1-\alpha)}{2q}.
		\]
		The last inequality uses $m\ge1$ and
		$\chi/(1+\chi)^2\le1/4$. Also
		\[
		|D^2h|/h\le C/q,\qquad |Dh|/h\le C/\sqrt q.
		\]
		The corresponding perturbations are again $o(q^{-1})$, proving the
		second assertion.
	\end{proof}
	
	\begin{prop}[Graphical gradient decay]\label{prop:graph-gradient-decay}
		On every exterior graphical covering,
		\begin{equation}\label{eq:strong-graph-gradient}
			|Du|\le Cq^{-\beta}e^{-\lambda(q+z)}.
		\end{equation}
	\end{prop}
	
	\begin{proof}
		Fix a coordinate index $i$ and put $v^\alpha=u_i^\alpha$.
		Differentiating \eqref{eq:graph-translator-system} gives
		\[
		L_uv^\alpha+B^d_{\alpha\delta}\partial_dv^\delta=0,
		\qquad
		B^d_{\alpha\delta}=-2g^{ac}g^{bd}u_c^\delta u_{ab}^\alpha.
		\]
		The coarse estimates imply
		\begin{equation}\label{eq:graph-system-coupling}
			|B|\le C|Du||D^2u|\le CS^{-1-2\gamma},
			\qquad |B|^2\le Cq^{-1-2\gamma}=o(q^{-1}).
		\end{equation}
		This coupling must be retained in arbitrary codimension.
		
		Where $f=|v|>0$, put $e=v/f$ and
		$\xi_a=\partial_av-e\partial_af$. Then $\langle e,\xi_a\rangle=0$,
		and the chain rule gives
		\[
		(L_u+b^d\partial_d)f
		=\frac1f g^{ab}\langle\xi_a,\xi_b\rangle
		-\sum_d\langle e,B^d\xi_d\rangle,
		\qquad b^d=\langle e,B^de\rangle.
		\]
		Uniform ellipticity and Young's inequality show that
		\begin{equation}\label{eq:graph-norm-inequality}
			\mathscr Lf\ge0,\qquad
			\mathscr L=L_u+b^d\partial_d+C_B|B|^2,
			\qquad |b|\le C|B|,
		\end{equation}
		for a fixed dimensional constant $C_B$. Thus
		Lemma~\ref{lem:graph-barriers} applies to this operator.
		
		Choose $0<\alpha<\min\{\gamma/2,1/4\}$ and
		$h=(1+\chi)^{-\alpha}$. By the coarse gradient estimate,
		\[
		f/h\le Cq^{-\gamma/2}(1+2q)^\alpha\longrightarrow0.
		\]
		Choose a large regular base radius $Q_0$ where both barrier
		inequalities hold, and choose $C_0$ so that $C_0\phi\ge f$ on
		$q=Q_0$. If $F=(f-C_0\phi)/h$ is positive somewhere, it attains a
		positive interior maximum: the covering is proper, its inner
		boundary is compact, and $\limsup F\le0$ at infinity.
		At that maximum $f>0$, so all norm calculations are smooth. The
		product rule gives
		\[
		\mathscr L(f-C_0\phi)
		=h(L_u+b\cdot D)F+2g^{ab}h_aF_b+F\mathscr Lh<0.
		\]
		This contradicts \eqref{eq:graph-norm-inequality} and
		$\mathscr L\phi<0$. Hence $f\le C_0\phi$. Applying the argument to
		the finitely many coordinate indices proves
		\eqref{eq:strong-graph-gradient}.
	\end{proof}
	
	\subsection{Height decay on a single graphical end}
	
	\begin{prop}\label{prop:graph-height-decay}
		If the graphical covering has degree one, there is a constant
		$c\in Q^\perp$ such that
		\begin{equation}\label{eq:graph-height-decay}
			|u-c|+|Du|\le Cq^{-\beta}e^{-\lambda(q+z)}.
		\end{equation}
		Thus the end is asymptotic to the affine plane $Q+c$.
	\end{prop}
	
	\begin{proof}
		On the full upper region $z\ge Z>R_0$, the gradient estimate gives
		\[
		\sup_y|Du(y,z)|\le Cz^{-\beta}e^{-2\lambda z}.
		\]
		Integrating $u_z$ shows that $u(y,z)$ tends uniformly in $y$ to a
		function $c(y)$. For any fixed $y_1,y_2$, integration along their
		horizontal segment and the displayed gradient bound show that
		$c(y_1)=c(y_2)$. Write this one constant vector as $c$.
		For $z\ge Z$, put $q_t=\sqrt{|y|^2+t^2}$. Since
		$\partial_t(q_t+t)=1+t/q_t\ge1$,
		\[
		|u(y,z)-c|\le C\int_z^\infty q_t^{-\beta}
		e^{-\lambda(q_t+t)}\dd t
		\le Cq^{-\beta}e^{-\lambda(q+z)}.
		\]
		
		For the lower region use $v_0=q-z$. Since $g^{-1}\le I$ as quadratic
		forms,
		\[
		L_uv_0
		=\frac{\tr(g^{-1})-g^{ab}q_aq_b}{q}+\frac zq-1
		\le\frac{n+Z}{q}-1<-\frac12
		\]
		when $z\le Z$ and $q$ is sufficiently large. Also $v_0\ge q/2$
		there. The fact that $Du\to0$ uniformly on a single exterior graph
		implies $u-c=o(q)$, by integration along radial segments from a fixed
		large base sphere.
		
		Fix $\varepsilon>0$. On $\{q>Q_0,z<Z\}$ compare each component of
		$\pm(u-c)$ with $C_0\phi+\varepsilon v_0$. Choose $C_0$ to dominate
		the compact inner boundary and the already estimated top boundary;
		this choice is independent of $\varepsilon$. At infinity the
		difference is negative because $u-c=o(q)$ and $v_0\ge q/2$.
		Since $L_u\phi<0$ and $L_uv_0<0$, a positive interior maximum is
		impossible. Letting $\varepsilon\downarrow0$ proves the height bound.
	\end{proof}

	\subsection{The flux of each end}
	
	\begin{lem}\label{lem:graph-end-flux}
		Let $C_R=\pi^{-1}(\partial B_R)$ on an exterior graphical covering,
		with the conormal pointing towards increasing base radius. Then
		\begin{equation}\label{eq:graph-end-flux}
			\left|\int_{C_R}\langle\nabla z,\eta\rangle\dd\sigma\right|
			\le CR^{m/2-2\beta}\longrightarrow0.
		\end{equation}
	\end{lem}
	
	\begin{proof}
		Set $J=\sqrt{\det(g_{ab})}$, and let $\nu$ be the outward Euclidean
		unit normal to the base sphere. Formula
		\eqref{eq:graph-conormal-measure} gives
		\[
		\langle\nabla z,\eta\rangle
		=\frac{g^{za}\nu_a}{\sqrt{g^{ab}\nu_a\nu_b}},\qquad
		\langle\nabla z,\eta\rangle\dd\sigma_g
		=Jg^{za}\nu_a\dd S.
		\]
		Thus the boundary measure is included exactly in the pulled-back
		flux density. The slope bound gives
		\[
		|Jg^{-1}-I|\le C|Du|^2.
		\]
		If the covering degree is $d$, its flat leading term is exactly
		\[
		d\int_{\partial B_R}\nu_z\dd S=0.
		\]
		Consequently Proposition~\ref{prop:graph-gradient-decay} gives
		\begin{align*}
			\left|\int_{C_R}\langle\nabla z,\eta\rangle\dd\sigma\right|
			&\le C R^{-2\beta}\int_{\partial B_R}
			e^{-2\lambda(R+z)}\dd S.
		\end{align*}
		The constant includes the finite covering degree.
		
		Let $\theta$ be the angle from the negative $z$-axis. Then
		$R+z=R(1-\cos\theta)$, and polar integration gives
		\[
		\int_{\partial B_R}e^{-2\lambda(R+z)}\dd S
		=C_mR^m\int_0^\pi e^{-2\lambda R(1-\cos\theta)}
		(\sin\theta)^{m-1}\dd\theta
		\le CR^{m/2}.
		\]
		Indeed, on $0\le\theta\le\pi/2$ use
		$1-\cos\theta\ge c\theta^2$ and the change of variable
		$t=\sqrt R\,\theta$; the remaining hemisphere is exponentially
		small. This includes $m=1$. Since $2\beta>m/2$, the result follows.
	\end{proof}
	
	\begin{proof}[Proof of Theorem~\ref{thm:main}]
		\smallskip\noindent\emph{The exact exhaustion.}
		Take $E_i$, $\pi_i:E_i\to D_i$ and $q_i=|\pi_i|$ from
		Lemma~\ref{lem:exterior-cover}. Fix $R_1=R_0+1$ and the compact set
		\[
		K_1:=K(R_1)
		=\Sigma\setminus\bigcup_{i=1}^s\{p\in E_i:q_i(p)>R_1\}.
		\]
		For every $R\ge R_1$, define
		\begin{align}
			\Omega_R
			&:=\Sigma\setminus\bigcup_{i=1}^s\{p\in E_i:q_i(p)>R\}
			\label{eq:Omega-exact}\\
			&=K_1\ \cup\ \bigcup_{i=1}^s
			\pi_i^{-1}\{\xi\in Q_i:R_1\le|\xi|\le R\}.
			\label{eq:Omega-compact-union}
		\end{align}
		Every annulus in \eqref{eq:Omega-compact-union} is a compact subset
		of the open base $D_i$, because $R_1>R_0$. Properness of $\pi_i$
		therefore makes its preimage compact. This proves compactness of
		$\Omega_R$. The definition shows that the domains are nested and
		that their union is all of $\Sigma$. In particular no assertion
		that $\pi_i^{-1}\{R_0<q_i\le R\}$ is compact is needed.
		
		\smallskip\noindent\emph{The boundary and its conormal.}
		Set $V_i(R)=\{p\in E_i:q_i(p)>R\}$. Its closure in $\Sigma$ is
		\[
		\overline{V_i(R)}^{\,\Sigma}
		=\{p\in E_i:q_i(p)\ge R\}.
		\]
		Indeed, for a sequence in $V_i(R)$ converging in $\Sigma$, the
		values $q_i$ are bounded above by bounded $|X|$. The sequence lies
		in the preimage of a compact base annulus $R\le q_i\le M$ wholly
		inside $D_i$; properness of $\pi_i$ keeps its limit in $E_i$.
		The reverse inclusion follows from $dq_i\ne0$. Thus no outer tail
		closure reaches a hidden interface or the compact core. For $R>R_1$,
		\begin{equation}\label{eq:Omega-boundary}
			\partial\Omega_R=\bigsqcup_{i=1}^s C_i(R),\qquad
			C_i(R)=\pi_i^{-1}(\partial B_R^{Q_i}),\qquad
			\eta_i=\frac{\nabla_\Sigma q_i}{|\nabla_\Sigma q_i|}.
		\end{equation}
		These are smooth compact boundaries for every such $R$, since
		$dq_i\ne0$. The artificial cuts at $R_1$ are interior interfaces
		in \eqref{eq:Omega-compact-union}; the seams at $z=\pm Z$ were
		already glued smoothly in Proposition~\ref{prop:ends}. Consequently
		there are no extra inner faces or corner contributions. Each cut
		is a base-sphere lift, not an intersection with an ambient sphere.
		
		\smallskip\noindent\emph{Vanishing flux and mean curvature.}
		All measures and conormals are induced on the parameter manifold,
		so intersecting ambient images still contribute their own sheets.
		By \eqref{eq:height} and the divergence theorem,
		\begin{equation}\label{eq:flux}
			\int_{\Omega_R}|\HH|^2\dd\mu
			=\sum_{i=1}^s\int_{C_i(R)}\langle\nabla z,\eta_i\rangle\dd\sigma
			\longrightarrow0.
		\end{equation}
		There are finitely many components, and
		Lemma~\ref{lem:graph-end-flux} bounds each term in absolute value
		by $C_i R^{m/2-2\beta}\to0$. Nonnegativity and monotone convergence
		therefore give $\HH\equiv0$. The inner flux of an isolated end need
		not vanish; it cancels when the compact core and end pieces are joined.
		
		\smallskip\noindent\emph{From minimality to the global affine plane.}
		Equations \eqref{eq:translator} and \eqref{eq:height} now give
		$dX(\nabla z)=V$ and $|\nabla z|=1$. Completeness provides the complete
		flow $\Theta_s$ of $\nabla z$, with
		\[
		X\circ\Theta_s=X+sV,\qquad z\circ\Theta_s=z+s.
		\]
		The first identity preserves $|A|$ along each trajectory; the second
		makes the trajectory escape every intrinsic compact set.
		Lemma~\ref{lem:intrinsic} therefore implies $A\equiv0$.
		For any fixed $p$, completeness and the Gauss formula give
		\[
		X(\exp_p v)=X(p)+dX_p(v),\qquad v\in T_p\Sigma.
		\]
		By Hopf--Rinow, $\exp_p$ is surjective. The displayed identity makes it
		injective and shows that $X$ is a bijective local isometry onto the
		affine plane $X(p)+dX_p(T_p\Sigma)$. Thus $X$ is a global isometry onto
		this plane, which is parallel to $V$.
	\end{proof}

	\bigskip\noindent
	Yongheng Han, Institute of Mathematics, Academy of Mathematics and Systems Science, Chinese Academy of Sciences, Beijing 100190, China; E-mail: hyh98@amss.ac.cn
	
\end{document}